\documentclass[11pt,reqno]{amsart}
\usepackage[T1]{fontenc}
\usepackage{lmodern}
\usepackage{amsmath,amssymb,amsthm}
\usepackage{microtype}
\newtheorem{theorem}{Theorem}[section]
\newtheorem{lemma}[theorem]{Lemma}
\newtheorem{proposition}[theorem]{Proposition}
\newtheorem{corollary}[theorem]{Corollary}
\theoremstyle{remark}
\newtheorem{remark}[theorem]{Remark}
\title[Integral Hodge classes of curves]{The integral Hodge conjecture for one-cycles on rationally connected varieties}
\author{Wenchuan Hu}
\author{Peihan Wu}
\address{School of Mathematics, Sichuan University, Chengdu 610064, P. R. China}
\email[Wenchuan Hu]{wenchuan@scu.edu.cn,huwenchuan@gmail.com}
\email[Peihan Wu]{3119567113@qq.com}
\date{20 November 2026}

\begin{document}

\begin{abstract}
We prove the integral Hodge conjecture for one-cycles on smooth
projective rationally connected complex varieties in every dimension,
including torsion classes. 
\end{abstract}

\maketitle

\section{Introduction}
Let \(X\) be a smooth projective rationally connected complex variety of
dimension \(d\). Every class in \(H_2(X^{\mathrm{an}},\mathbb Z)\) has
a positive multiple represented by an algebraic one-cycle. Soul\'e and
Voisin asked whether the class itself is always algebraic
\cite[\S 2, p.~113]{SouleVoisin}. Under Poincar\'e duality this is the
degree \(2d-2\) part of Voisin's question about the integral Hodge
conjecture in degrees \(4\) and \(2d-2\)
\cite{VoisinQuestion}. H\"oring
and Voisin restated the curve case in \cite[Question~1.3]{HV}.
Koll\'ar asked whether rational curves generate \(H_2(X^{\mathrm{an}},\mathbb Z)\)
\cite[Question~3(1)]{KollarCurves}. Tian and Zong proved that rational
curves generate \(\operatorname{CH}_1(X)\) \cite[Theorem~1.3]{TZ}.
Thus Koll\'ar's question is equivalent to surjectivity of the integral
cycle class map for one-cycles.

\begin{theorem}\label{thm:main}
Let \(X\) be a smooth projective rationally connected variety over
\(\mathbb C\) of dimension \(d\geq 1\). Then the integral cycle class map
\[
   \operatorname{cl}_X\colon \operatorname{CH}_1(X)
      \longrightarrow H^{2d-2}(X^{\mathrm{an}},\mathbb Z)
\]
is surjective. More precisely, \(H_2(X^{\mathrm{an}},\mathbb Z)\) is
generated by the fundamental classes of integral rational curves in \(X\).
\end{theorem}

Here homology and cohomology are singular, and the cycle class of an
integral curve is the Poincar\'e dual of the pushforward of the
complex-oriented fundamental class of its normalization. For \(d\geq 2\),
rational connectedness implies \(H^{2,0}(X)=0\). Indeed, a holomorphic
two-form restricts to zero as a section of \(\bigwedge^2 R^*\Omega_X^1\)
on each very free curve \(R\), and deformations of such curves cover a
dense open subset. Hard Lefschetz carries \(H^2(X^{\mathrm{an}},\mathbb Q)\)
onto \(H^{2d-2}(X^{\mathrm{an}},\mathbb Q)\) by multiplication by the
\((d-2)\)-nd power of an ample class. The Lefschetz \((1,1)\) theorem
therefore gives surjectivity with rational coefficients. Every integral
class in degree \(2d-2\) is a Hodge class, including torsion classes,
whose complexification is zero. When \(d=1\), the target is \(H^0(X,\mathbb Z)\)
and the fundamental class of the rational curve \(X\) gives its generator.
The integral question asks for the index of the curve classes in the
free quotient of \(H_2\) and for the torsion classes in the image.

Voisin proved the integral Hodge conjecture for curves on uniruled
threefolds \cite{VoisinThree}. H\"oring and Voisin proved
surjectivity for smooth Fano fourfolds and for smooth Fano fivefolds of
index two \cite[Theorem~1.7]{HV}. For smooth Fano \(d\)-folds of
index \(d-3\), Floris obtained the result for \(d\geq8\)
\cite[Theorem~1.4]{Floris}, and Liu completed this case
for all \(d\geq4\)
\cite[Corollary~1.3]{JieLiu}. In dimension four,
Theorem~\ref{thm:main} gives algebraicity in degree six for every smooth
projective rationally connected fourfold, without a positivity assumption
on its anticanonical divisor. In arbitrary dimension, Voisin deduced
surjectivity from the Tate conjecture for divisors on smooth projective
surfaces over finite fields \cite[Theorem~1.6]{VoisinCurve}.

Our proof uses the local sphere families and the compact fixed-bundle
construction of Du, Guo and Xie \cite{DGX}. A smooth sphere represents
any prescribed integral class, up to a sign chosen to make its tangent
Chern number nonnegative. The corresponding smooth complex bundle on
the source admits a holomorphic structure with vanishing first
cohomology. We carry out the disk replacements on this fixed parameter
bundle and retain the global homotopy from the replaced map to a
holomorphic sphere. The original disk and each transition annulus lie
in a contractible target ball. Relative integral homology then gives
\[
 f_*[\mathbb P^1]=s_*[\mathbb P^1]
                   +\sum_i(g_i)_*[\mathbb P^1].
\]
Each inserted sphere has its complex orientation. Subtracting these
algebraic classes recovers the prescribed class, including its torsion
part. The compact reconstruction and the integral class calculation are
recorded in Proposition~\ref{prop:graft} and Lemma~\ref{lem:disk-class}.

For the applications, let $W$ be a connected smooth projective complex
variety. Write $H_{2,\mathrm{alg}}(W,\mathbb Z)$ for the image of its
integral cycle class map in $H_2(W^{\mathrm{an}},\mathbb Z)$, and let
$\operatorname{Hdg}_2(W,\mathbb Z)$ consist of the integral homology
classes whose complexifications have Hodge type $(-1,-1)$. Set
\[
 D_2(W)=\frac{H_2(W^{\mathrm{an}},\mathbb Z)}
                  {H_{2,\mathrm{alg}}(W,\mathbb Z)},
 \qquad
 Z_2(W)=\frac{\operatorname{Hdg}_2(W,\mathbb Z)}
                  {H_{2,\mathrm{alg}}(W,\mathbb Z)}.
\]
These conventions include torsion classes; both groups are zero for a
point. If $r=\dim W\geq1$, Poincar\'e duality identifies $Z_2(W)$
with the usual integral Hodge defect $Z^{2r-2}(W)$.

\begin{theorem}[Rationally connected fibrations]\label{thm:general-fibration}
Let $p:V\to B$ be a projective surjective morphism between connected
smooth projective complex varieties whose geometric generic fiber is
rationally connected. Proper pushforward induces isomorphisms
\[
 D_2(V)\xrightarrow{\ \sim\ }D_2(B),
 \qquad Z_2(V)\xrightarrow{\ \sim\ }Z_2(B).
\]
In particular, the integral Hodge conjecture for one-cycles holds on
$V$ if and only if it holds on $B$.
\end{theorem}

This application uses Tian's low-degree comparison for Kato homology
\cite{TianLaurent}. Theorem~\ref{thm:main} verifies its rationally
connected hypothesis in every dimension. Singular fibers are allowed.
When $p$ is smooth, we also give a direct proof: the homological kernel
is generated by rational curves in any one fixed fiber, and every curve
on the base lifts with degree one by Graber--Harris--Starr
(Proposition~\ref{prop:smooth-fibration}).

\begin{corollary}\label{cor:mrc-small}
Let $V$ be a connected smooth projective complex variety. If its maximal
rationally connected quotient has dimension at most two, then $V$
satisfies the integral Hodge conjecture for one-cycles.
\end{corollary}

There is no bound on the dimension of $V$ in this corollary. More
generally, the same conclusion holds whenever a smooth projective
birational model of $V$ admits a rationally connected fibration over a
smooth projective curve or surface. The distinction between all
homology classes and Hodge classes on such a base is retained in
Theorem~\ref{thm:general-fibration}.

Tian also related zero-cycles over Laurent series fields to
one-cycles on rationally connected varieties over their residue fields
\cite{TianLaurent}. We verify his finite-coefficient hypothesis in all
dimensions, first over $\mathbb C$ and then over every algebraically
closed field of characteristic zero.

\begin{corollary}\label{cor:laurent}
Let $k$ be an algebraically closed field of characteristic zero and
let $X$ be a smooth projective geometrically rationally connected
variety over $k((t))$. The degree map
\[
 \deg:\operatorname{CH}_0(X)\longrightarrow\mathbb Z
\]
is an isomorphism.
\end{corollary}

For a regular projective model with reduced simple normal crossings
special fiber $E$, Tian's degeneration theorem also gives
surjectivity of the one-cycle class map on $E$ with finite
coefficients. Over $\mathbb C$, we obtain integral surjectivity by a
finite-generation argument (Corollary~\ref{cor:special}). For a smooth
family over a projective complex curve, one section and the rational
curves in a single fiber generate the full second integral homology,
with the monodromy relations made explicit in
Corollary~\ref{cor:family}. Finally,
Corollary~\ref{cor:curve-lattice} identifies the numerical curve
lattice with the full integral dual of the Picard group.

\section{Compact holomorphic replacement}\label{sec:jets}

Write $\Sigma=\mathbb P^1(\mathbb C)$, with its complex orientation, and let
$w$ be the standard affine coordinate at $0$. We use the following first-jet
property for a compact complex manifold $Y$. For every $(x,b)\in TY$ there
are a neighborhood $P\subset TY$ of $(x,b)$ and a jointly holomorphic map
\begin{equation}\label{eq:jet}
 G:\Sigma\times P\longrightarrow Y,\qquad
 G(0;x',b')=x',\quad \partial_wG(0;x',b')=b'.
\end{equation}

\begin{lemma}[Du--Guo--Xie]\label{lem:jet}
If $X$ is smooth, projective and rationally connected over $\mathbb C$,
then its analytification satisfies \eqref{eq:jet}, including at zero
tangent vectors.
\end{lemma}

This is \cite[Proposition~3.5]{DGX} for a point base. It follows from
Koll\'ar's finite-jet theorem
\cite[Definition--Theorem~2.1(5)]{KollarFund} and smoothness of first-jet
evaluation at a sufficiently free rational curve. We use this result
in the form stated above.

We use the disk construction of Gournay \cite[\S3.1]{Gournay} in the
form developed by Du, Guo and Xie
\cite[Lemmas~5.1--5.2 and Theorem~7.1]{DGX}. We retain the fixed
parameter bundle and the target-valued reconstruction from Step~6 of
that theorem. The next proposition records the global homotopy and the
local boundary control needed for the integral homology calculation.
Its proof includes the uniform estimates on which that additional
control depends.

\begin{proposition}\label{prop:graft}
Let \(Y\) be a compact complex manifold with the first-jet sphere
families described above and let \(s:\Sigma\to Y\) be smooth,
where \(\Sigma=\mathbb P^1(\mathbb C)\). Suppose there are a holomorphic
vector bundle \(V\) on \(\Sigma\) with \(H^1(\Sigma,V)=0\) and a smooth
complex-linear bundle isomorphism \(J:V\to s^*TY\).
There is a smooth map \(s_\theta:\Sigma\to Y\) homotopic to a
holomorphic map \(f:\Sigma\to Y\). The following conditions describe
the restriction of \(s_\theta\) to the disks and their complement.

There are finitely many disjoint closed coordinate disks \(D_i^+\),
with centered coordinates \(\zeta_i\), and concentric cores \(D_i^-\),
where \(D_i^\pm=\{|\zeta_i|\leq\sigma_i\pm h_i\}\) and
\(0<h_i<\sigma_i/4\). The maps \(s_\theta\) and \(s\) agree off
the disks and on their outer collars. In a target coordinate ball
\(B_i\subset Y\) lie both \(s(D_i^+)\) and
\(s_\theta(D_i^+\setminus\operatorname{int}D_i^-)\).
On \(D_i^-\) the map \(s_\theta\) has the form \(H_{i,1}\), where
\[
 H_{i,t}(\zeta_i)
   =G_i(\sigma_i^2/\zeta_i\,;\,m_i+t a_i\zeta_i,b_i),
 \qquad 0\leq t\leq 1 .
\]
Here the point and tangent parameters are written in target coordinates,
and the argument at \(\zeta_i=0\) is \(\infty\). Each \(H_{i,t}\)
maps \(\partial D_i^-\) into \(B_i\). The holomorphic sphere
\(g_i(w)=G_i(w;m_i,b_i)\) maps
\(\{|w|\leq\sigma_i^2/(\sigma_i-h_i)\}\) into \(B_i\).
\end{proposition}

\begin{proof}
\emph{Step 1. A fixed parameter bundle.}
Fix smooth Hermitian metrics on $\Sigma$ and $V$. The local addition
of \cite[Lemma~4.1]{DGX}, composed with $J$, gives a smooth map
$\Phi(z,\xi)$ near the zero section of $V$, holomorphic in each
fiber, with
\[
 \Phi(z,0)=s(z),\qquad D_\xi\Phi(z,0)=J_z.
\]
Compactness permits a fixed disk bundle on which $D_\xi\Phi$ is
invertible. The map $J$ need only be smooth and complex-linear;
all its base dependence is included in the coefficient below.

In a holomorphic frame for \(V\) over a source chart, let \(q\)
denote the fiber coordinate and write \(\widehat\Phi=\varphi\circ\Phi\)
for the expression of \(\Phi\) in target coordinates. The equation for the graph
\(z\mapsto\Phi(z,v(z))\) to be holomorphic is
\[
 \bar\partial_V v+A_0(z,v(z))=0,\qquad
 A_0(z,q)=(D_q\widehat\Phi)^{-1}\partial_{\bar z}
                    \widehat\Phi(z,q)\,d\bar z .
\]
The source derivative is taken at fixed \(q\). Target coordinate
derivatives cancel, and transition matrices for holomorphic frames of
\(V\) have zero \(\bar\partial\)-derivative. Thus \(A_0\) takes values
in \(\Lambda^{0,1}T^*\Sigma\otimes V\) over the base point, is smooth
in the base and is holomorphic in the fiber. We solve all subsequent
equations using this same \(\bar\partial_V\).

\smallskip
\emph{Step 2. A local replacement and thin-annulus estimates.}
For a center \(c\) in a source chart let \(\zeta=z-z(c)\). Choose a
target chart whose image is a convex ball containing the coordinate
of \(s(c)\). The expansion at \(c\) is
\[
 \widehat\Phi(z,q)
     =m(q)+a(q)\zeta+b(q)\bar\zeta+O(|\zeta|^2).
\]
The coefficients depend holomorphically on \(q\), since smooth
base differentiation commutes with the Cauchy--Riemann equations in
the fiber parameter.
Fix a sphere family \(G\) near \((m(0),b(0))\). For \(0<\theta<1/4\) and
sufficiently small \(0<\sigma\leq\theta\), let \(h=\theta\sigma\)
and \(D^\pm=\{|\zeta|\leq\sigma\pm h\}\). The family
of \cite[formula~(5.4)]{DGX} specializes to
\begin{equation}\label{eq:graft-core}
 H(z,q)=G\bigl(\sigma^2/\zeta\,;\,m(q)+a(q)\zeta,b(q)\bigr).
\end{equation}
The target chart identifies the two jet parameters with a point and a
tangent vector at that point. At \(\zeta=0\) we use the sphere
coordinate \(1/w=\zeta/\sigma^2\). Thus \(H\) is jointly holomorphic
on a neighborhood of \(D^+\) times a parameter ball.

We make the choices uniform before selecting the disks. At each
initial center fix the charts, frame, and jet family. Shrink the
neighborhood of possible centers to a relatively compact one, and
shrink the parameter ball and the upper bound on disk radii. Then
all \((m(q)+t a(q)\zeta,b(q))\), \(0\leq t\leq1\), lie in a fixed
compact subset of the jet family domain. Since \(G(0;x,b)=x\),
we can arrange that \(\widehat\Phi(z,q)\) on these disks and the
coordinate of \(G(w;m(q)+t a(q)\zeta,b(q))\) for \(|w|\leq 2\sigma\)
lie in the same convex coordinate ball, with a positive margin. The
Taylor coefficients vary continuously with the center. Compactness
gives finitely many such neighborhoods covering \(\Sigma\), common
Taylor bounds, a common upper bound on \(\|(D_q\widehat\Phi)^{-1}\|\),
and a common parameter radius \(3r>0\) in the selected frames.
Write \(B_{3r}\supset B_{2r}\supset B_r\) for the corresponding
parameter balls.

On the annulus \(\sigma-h\leq|\zeta|\leq\sigma+h\) we have
\(|\sigma^2/\zeta|\leq2\sigma\). Taylor expansion of \(G\) in \(w\)
at zero and the expansion of \(\widehat\Phi\) give in target coordinates
\[
 \widehat H-\widehat\Phi
    = b(q)\bigl(\sigma^2/\zeta-\bar\zeta\bigr)+O(\sigma^2)=O(h).
\]
Indeed, \(\bigl|\sigma^2-|\zeta|^2\bigr|/|\zeta|\leq3h\) and
\(\sigma^2\leq h\). The estimate holds on \(B_{3r}\), so the Cauchy
estimates in \(q\) give \(D_q(\widehat H-\widehat\Phi)=O(h)\) on
\(B_{2r}\).

Choose a smooth radial cutoff \(0\leq\eta\leq1\), equal to one on an
inner collar and zero on an outer collar of the annulus, with
\(|d\eta|\leq C/h\). Set
\(\Xi=(1-\eta)\widehat\Phi+\eta\widehat H\) there. Convexity keeps
its values in the target chart. For a common sufficiently small upper
bound on \(\theta\), the estimates give
\[
 \bigl\|(D_q\widehat\Phi)^{-1}(D_q\Xi-D_q\widehat\Phi)\bigr\|
 \leq C h<1/2
\]
on \(B_{2r}\). Hence \(D_q\Xi\) has a uniformly bounded inverse.
At fixed \(q\), \(\partial_{\bar z}\widehat H=0\), and therefore
\[
 \partial_{\bar z}\Xi=(1-\eta)\partial_{\bar z}\widehat\Phi
        +(\partial_{\bar z}\eta)(\widehat H-\widehat\Phi)=O(1).
\]
The coefficient
\(A_{\rm ann}=(D_q\Xi)^{-1}\partial_{\bar z}\Xi\,d\bar z\) is
uniformly bounded on \(B_{2r}\). It is holomorphic in \(q\), so its
first fiber derivative is uniformly bounded on \(B_r\). It equals
\(A_0\) on the outer collar and zero on the inner collar.

\smallskip
\emph{Step 3. Globalization and a fixed point.}
For each sufficiently small \(\theta\) choose finitely many pairwise
disjoint closed outer disks \(D_i^+\) whose complement has area less
than \(\theta\). To do this, triangulate the source so that each
closed triangle lies in one of the allowed center charts. In each
triangle interior, coordinate disks of arbitrarily small radius and
with closure in that interior form a Vitali cover. A disjoint subfamily
covers almost everywhere and a finite subfamily leaves area less than \(\theta/2\)
uncovered. The finite disks may be shrunk slightly to
separate their closures, keeping the uncovered area below \(\theta\);
use the resulting radii to define \(\sigma_i\) and \(h_i\). The edges
have area zero. The smooth area density is uniformly comparable with
Euclidean area on the chosen compact charts. Consequently
\[
 \sum_i\sigma_i^2\leq C,\qquad
 \sum_i\operatorname{area}(D_i^+\setminus D_i^-)
       \leq C\sum_i\sigma_i h_i\leq C\theta .
\]
Thus \(U_\theta=\Sigma\setminus\bigcup_i\operatorname{int}D_i^-\)
has area at most \(C\theta\).

Use \(H\) on each core, \(\varphi^{-1}\Xi\) on its annulus, and
\(\Phi\) outside the disks. Agreement on collars gives a smooth
family \(\Phi_\theta(z,\xi)\), holomorphic in \(\xi\).
Since the frame norms are uniformly comparable on the finite cover,
a fixed Hermitian disk bundle \(\|\xi\|\leq\rho\) lies in \(B_r\)
in every applicable frame. On this bundle the coefficients
\(0,A_{\rm ann},A_0\) glue to a smooth coefficient \(A_\theta\).
There is a constant \(M\), independent of \(\theta\) and of the
number and radii of the disks, such that
\begin{equation}\label{eq:graft-bounds}
 |A_\theta(z,\xi)|+\|D_\xi A_\theta(z,\xi)\|\leq M,\qquad
 A_\theta(z,\cdot)=0\quad(z\notin U_\theta).
\end{equation}
In every holomorphic frame and target chart we have
\[
 \partial_{\bar z}\widehat\Phi_\theta\,d\bar z
       =D_q\widehat\Phi_\theta\, A_\theta.
\]
On the cores both sides vanish by joint holomorphy. On a core we use only the sufficient equation
\(\bar\partial_Vv=0\); invertibility of \(D_qH\) there is not
required. Thus the coefficient identity also applies where \(D_qH\)
is singular.

Since \(H^1(\Sigma,V)=0\), the Dolbeault operator has a bounded right
inverse
\[
 Q:L^4(\Sigma,\Lambda^{0,1}T^*\Sigma\otimes V)\longrightarrow
       W^{1,4}(\Sigma,V),\qquad \bar\partial_VQ=\mathrm{id}.
\]
For instance, take
\(Q=\bar\partial_V^*(\bar\partial_V\bar\partial_V^*)^{-1}\)
on \((0,1)\)-forms. The harmonic space vanishes, and the displayed
bound follows from elliptic estimates. The Sobolev embedding in real
dimension two bounds \(Q\) into \(C^0(\Sigma,V)\). These bounds depend
only on the fixed bundle and metrics. See also \cite[\S2.1 and Lemma~4.5]{DGX}.

On the closed ball of continuous sections \(\|u\|_{C^0}\leq\rho/2\)
set \(T_\theta(u)=-Q\bigl(A_\theta(\cdot,u(\cdot))\bigr)\).
By \eqref{eq:graft-bounds} and the area bound,
\[
 \|T_\theta(u)\|_{C^0}\leq C\theta^{1/4},\qquad
 \|T_\theta(u)-T_\theta(u')\|_{C^0}
        \leq C\theta^{1/4}\|u-u'\|_{C^0}.
\]
For the second inequality integrate the fiber derivative along the
segment from \(u(z)\) to \(u'(z)\), then take the \(L^4\) norm on
\(U_\theta\). Choose a single \(\theta\) so that these estimates make
\(T_\theta\) a contraction of the ball to itself. The fixed point
\(v\) lies in \(W^{1,4}\) and satisfies
\(\bar\partial_Vv+A_\theta(z,v(z))=0\).
For this finite disk family the Sobolev chain rule applies locally to
\(f(z)=\Phi_\theta(z,v(z))\). The displayed coefficient identity gives
\(\bar\partial f=0\) in target coordinates, including across the
collars. The Weyl lemma for \(\bar\partial\) gives holomorphicity.

Set \(s_\theta(z)=\Phi_\theta(z,0)\). The maps
\(z\mapsto\Phi_\theta(z,tv(z))\), \(0\leq t\leq1\), give a continuous
homotopy on \(\Sigma\) from \(s_\theta\) to \(f\). For each selected
disk, take \(m_i=m(0), a_i=a(0), b_i=b(0)\) in its chosen chart.
Formula \eqref{eq:graft-core} at \(q=0\) gives the asserted core
map. The common chart chosen in Step 2 contains the annular
interpolation at \(q=0\), the initial disk, and the \(G_i\)-values
with the stated parameters when \(|w|\leq2\sigma_i\). Since
\(\sigma_i^2/(\sigma_i-h_i)<2\sigma_i\), it contains both the moving
core boundary and the image under \(g_i\) of the stated \(w\)-disk.
\end{proof}

\begin{remark}\label{rem:fixed-bundle}
The bundle $V$ is smoothly isomorphic to $s^*TY$, the pullback along
the original map. The construction uses $V$ as a parameter bundle
throughout. It does not identify $V$ with the pullback tangent bundle
of the replaced map or of $f$. The derivative of the parameter family
may be singular on the cores, where joint holomorphy supplies the
required equation. Only the annular derivatives are inverted.
\end{remark}

\section{The integral class of a disk replacement}
\label{sec:homology}

We orient $\Sigma=\mathbb{P}^{1}(\mathbb{C})$ by its complex structure
and use integer coefficients throughout. The next lemma computes the
contribution from a single disk of Proposition~\ref{prop:graft}.

\begin{lemma}\label{lem:disk-class}
Fix a disk from Proposition~\ref{prop:graft} and suppress its index.
Let $D=D^{+}$ be the closed outer disk, $K=D^{-}$ its closed core,
and $B\subset Y$ its target coordinate ball.
On the oriented double $D\cup_{\partial D}(-D)$, let $u$ equal the
grafted map $s_\theta$ on the positive copy and $s$ on the negative
copy. Let $m_0,a_0,b_0$ be the point and Taylor coefficients denoted
by $m_i,a_i,b_i$ in the proposition, and let $g$ be the holomorphic
sphere $w\mapsto G(w;m_0,b_0)$. Then
\[
 u_*[D\cup_{\partial D}(-D)]=g_*[\Sigma]\quad\text{in } H_2(Y,\mathbb{Z}).
\]
\end{lemma}

\begin{proof}
The maps on the two copies agree along $\partial D$. Since $B$ is
contractible, the exact sequence of the pair gives an isomorphism
\[
 H_2(Y,\mathbb{Z})\longrightarrow H_2(Y,B;\mathbb{Z}).
\]
The negative copy and the annulus $D\setminus\operatorname{int}(K)$
map into $B$. Hence in relative homology the double is represented by
the image of $[K,\partial K]$ under the map
\[
 \zeta\longmapsto G(\sigma^2/\zeta;m_0+a_0\zeta,b_0).
\]
Replace $a_0\zeta$ by $t a_0\zeta$, $1\geq t\geq0$.
The parameter stays in the domain of $G$ on all of $K$.
On $\partial K$ we have $|w|=\sigma^2/(\sigma-h)\leq2\sigma$,
so the choice of the target ball keeps the boundary in $B$ for
the entire homotopy. This gives the same relative class as
$\zeta\mapsto g(\sigma^2/\zeta)$.

The map $\zeta\mapsto\sigma^2/\zeta$, taking $0$ to $\infty$, carries
$K$ biholomorphically onto the exterior disk
$\{|w|\geq\sigma^2/(\sigma-h)\}\cup\{\infty\}\subset\Sigma$. It preserves the complex
orientation. The complementary disk maps into $B$ under $g$, so the
relative class of this exterior disk is the image of $g_*[\Sigma]$ in
$H_2(Y,B;\mathbb{Z})$. The isomorphism above gives the claimed
identity and its positive sign.
\end{proof}

For the finite family of disks of Proposition~\ref{prop:graft}, choose
oriented fundamental chains of the disks and of the complement of their interiors
using a triangulation adapted to the boundary circles. When the
pushforwards by $s_\theta$ and $s$ are subtracted, the chains of the
complement cancel. On each disk the difference is the fundamental
cycle of the double pushed forward by the map in
Lemma~\ref{lem:disk-class}. Since $f$ is homotopic to $s_\theta$ on
all of $\Sigma$, summing gives
\begin{equation}\label{eq:integral-graft}
 f_*[\Sigma]=s_*[\Sigma]+\sum_{i=1}^{N}(g_i)_*[\Sigma]
 \qquad\text{in }H_2(Y,\mathbb{Z}).
\end{equation}
The target ball used for the relative calculation may differ from
disk to disk. Each term in \eqref{eq:integral-graft} is an absolute
integral class.

\section{The main theorem and the integral curve lattice}

\begin{proof}[Proof of Theorem~\ref{thm:main}]
Write $Y=X^{\mathrm{an}}$. A smooth projective rationally connected
complex variety is topologically simply connected
\cite[Proposition~2.3]{KollarFund}. The integral Hurewicz theorem
therefore identifies $\pi_2(Y)$ with $H_2(Y,\mathbb{Z})$.
Let $\beta$ be any class in this group.

Choose $\varepsilon\in\{1,-1\}$ so that
\[
 e=\langle c_1(TY),\varepsilon\beta\rangle\geq0 .
\]
By Hurewicz and smooth approximation there is a smooth
$s:\Sigma\to Y$ with $s_*[\Sigma]=\varepsilon\beta$.
Complex vector bundles of rank $d$ on the two-sphere are classified,
as smooth complex bundles, by their first Chern number. Indeed, in
the clutching description the determinant induces an isomorphism
$\pi_1(\mathrm{GL}_d(\mathbb{C}))\to\pi_1(\mathbb{C}^*)$.
Thus $s^*TY$ admits a smooth complex-linear isomorphism from
\[
 V=\mathcal{O}_{\mathbb{P}^1}(e)\oplus
   \mathcal{O}_{\mathbb{P}^1}^{\oplus(d-1)} .
\]
This choice of holomorphic structure uses only the initial smooth bundle
$s^*TY$. It satisfies $H^1(\Sigma,V)=0$. Applying
Lemma~\ref{lem:jet} and Proposition~\ref{prop:graft}, and then
\eqref{eq:integral-graft}, gives
\[
 \beta=\varepsilon\left(f_*[\Sigma]-\sum_{i=1}^{N}(g_i)_*[\Sigma]\right).
\]
For a torsion class $\beta$ the Chern number already vanishes, so we
may take $\varepsilon=1$ and $V=\mathcal{O}_{\mathbb{P}^1}^{\oplus d}$.

By projectivity and GAGA \cite{Serre}, the holomorphic maps $f,g_i$
are analytifications of algebraic morphisms. A constant morphism
contributes zero. A nonconstant morphism $u:\mathbb{P}^1\to X$
factors through the normalization $C^\nu$ of its integral image
curve $C$. The finite map $\mathbb{P}^1\to C^\nu$ forces $C^\nu$
to have genus zero by Riemann--Hurwitz. Its degree is the
multiplicity of $[C]$ in $u_*[\mathbb{P}^1]$, both for algebraic
one-cycles and for their singular homology classes. The displayed
identity therefore expresses $\beta$ as an integral linear
combination of fundamental classes of integral rational curves.
Integral Poincar\'e duality identifies the resulting surjection
onto $H_2(Y,\mathbb{Z})$ with the surjectivity of the cycle class
map in the statement.
\end{proof}

In Voisin's notation \cite[\S1 and Remark~2.2]{VoisinCurve},
the quotient $Z^{2d-2}(X)$ of the integral
Hodge classes by the subgroup of algebraic classes is consequently
zero. The same holds for $Z^{2d-2}_{\mathrm{rat}}(X)$, where the
denominator is the subgroup generated by classes of rational curves.
An example of the torsion statement appears in
\cite[Example~4(2)]{KollarCurves}: on the Artin--Mumford threefold a
nonzero class of order two is the difference of the classes of two
smooth rational curves.

\begin{corollary}[The integral curve lattice]\label{cor:curve-lattice}
Let $X$ be a smooth projective rationally connected complex variety.
Write $\operatorname{CH}_1(X)_{\mathrm{hom}}$ for the kernel of the
integral cycle class map and set
$A_1^{\mathrm{hom}}(X)=\operatorname{CH}_1(X)/
\operatorname{CH}_1(X)_{\mathrm{hom}}$. Let $N_1(X)_{\mathbb Z}$ be the integral group of
one-cycles modulo numerical equivalence. Intersection with line bundles
induces an isomorphism
\[
N_1(X)_{\mathbb Z}\simeq\operatorname{Hom}(\operatorname{Pic}(X),\mathbb Z)
\]
and an exact sequence
\[
0\longrightarrow H_2(X^{\mathrm{an}},\mathbb Z)_{\mathrm{tors}}
\longrightarrow A_1^{\mathrm{hom}}(X)
\longrightarrow\operatorname{Hom}(\operatorname{Pic}(X),\mathbb Z)
\longrightarrow0.
\]
The sequence splits noncanonically.
\end{corollary}
\begin{proof}
For $\dim X=0$ the assertions are immediate. Otherwise, rational
connectedness gives $H^1(X,\mathcal O_X)=
H^2(X,\mathcal O_X)=0$. The exponential sequence and GAGA identify
$\operatorname{Pic}(X)$ with $H^2(X^{\mathrm{an}},\mathbb Z)$.
Since $H_1(X^{\mathrm{an}},\mathbb Z)=0$, the universal coefficient
theorem identifies the latter with
$\operatorname{Hom}(H_2(X^{\mathrm{an}},\mathbb Z),\mathbb Z)$.
The main theorem identifies $A_1^{\mathrm{hom}}(X)$ with
$H_2(X^{\mathrm{an}},\mathbb Z)$. The asserted homomorphism is
therefore the canonical map of a finitely generated abelian group to
its double dual. Its kernel is the torsion subgroup, and its target is
free. Its kernel on cycles is precisely numerical equivalence, since
numerical equivalence of one-cycles is tested by intersection with
line bundles.
\end{proof}

\begin{corollary}[Integral intersection functionals]\label{cor:dual-cycles}
Let $L_1,\ldots,L_\rho$ be a basis of $\operatorname{Pic}(X)$, where
$X$ is as in Corollary~\ref{cor:curve-lattice}. There are integral
linear combinations $z_1,\ldots,z_\rho$ of rational curves such that
\[
 L_i\cdot z_j=\delta_{ij}\qquad(1\leq i,j\leq\rho).
\]
If $\operatorname{Pic}(X)=\mathbb Z[L]$ with $L$ ample, then
\[
 \gcd\{L\cdot C:C\subset X\text{ an integral rational curve}\}=1.
\]
\end{corollary}
\begin{proof}
Apply Corollary~\ref{cor:curve-lattice} to the dual basis and then
Theorem~\ref{thm:main}. In rank one, the degrees of rational curves
therefore generate the whole group $\mathbb Z$.
\end{proof}

The cycles $z_j$ may have negative coefficients. The lattice statement
concerns the image of the cycle map; it makes no assertion about its
kernel. In particular, it neither identifies rational equivalence
with homological equivalence nor forces $H_2(X^{\mathrm{an}},\mathbb Z)$
to be torsion-free.

\section{Finite coefficients and zero-cycles}\label{sec:laurent}

\begin{proposition}\label{prop:finite-coefficients}
Let $k$ be an algebraically closed field of characteristic zero, and let
$Y/k$ be a smooth projective rationally connected variety of dimension
$m\geq 1$. For every integer $n>0$, the cycle class map
\[
 \operatorname{CH}_1(Y)/n\longrightarrow
 H^{2m-2}_{\mathrm{\acute{e}t}}(Y,\mathbb Z/n(m-1))
\]
is surjective.
\end{proposition}

\begin{proof}
For $k=\mathbb C$, simple connectedness gives
$H_1(Y^{\mathrm{an}},\mathbb Z)=0$, so the universal coefficient theorem
identifies $H_2(Y^{\mathrm{an}},\mathbb Z)/n$ with
$H_2(Y^{\mathrm{an}},\mathbb Z/n)$. Theorem~\ref{thm:main},
Poincar\'e duality, and Betti--\'etale comparison give the assertion.

For general $k$, choose a finitely generated field of definition
$F\subset k$ over $\mathbb Q$, and let $k_0$ be the algebraic closure
of $F$ in $k$. Rational connectedness descends to the resulting smooth
projective model $Y_0/k_0$: a nonempty open locus of very free maps of
some fixed degree has a $k_0$-point because $k_0$ is algebraically
closed. Embed $k_0$ in $\mathbb C$. For either algebraically closed
extension $k_0\subset k$ or $k_0\subset\mathbb C$, the pullback on
$\operatorname{CH}_1/n$ is an isomorphism by
\cite[Theorem~2.2]{Akhtar}; here degree-zero higher Chow groups with
finite coefficients are ordinary Chow groups modulo $n$. The
corresponding pullback on finite-coefficient \'etale cohomology is an
isomorphism by proper base change \cite[Tag~0DDG]{Stacks}. Compatibility with cycle classes
reduces the assertion to the complex case.
\end{proof}

\begin{proof}[Proof of Corollary~\ref{cor:laurent}]
Tian's criterion asks for the finite-coefficient surjectivity of
Proposition~\ref{prop:finite-coefficients} on every smooth projective
rationally connected variety over $k$ of dimension at most $\dim X$;
see \cite[Theorem~1.1(2), preprint version]{TianLaurent}. The proposition
verifies this hypothesis for every positive integer $n$. In dimension
zero the required target is zero. Tian's theorem therefore gives the
degree isomorphism.
\end{proof}

In applications of \cite{TianLaurent}, theorem numbers refer to the
explicitly identified preprint version arXiv:2010.04996v1. Its Laurent
field criterion and degeneration theorem supply the implications used
here; we do not repeat their proofs.

\begin{corollary}[Curves on the special fiber]\label{cor:special}
Let \(k\) and \(X/k((t))\) be as in Corollary~\ref{cor:laurent}.
Let \(\mathcal X\) be a projective flat regular model over \(k[[t]]\)
whose reduced special fiber \(E=(\mathcal X_0)_{\mathrm{red}}\) is a simple
normal crossings divisor. For every \(n>0\) the cycle class map
\[
 \operatorname{CH}_1(E)/n \longrightarrow
 H^{\mathrm{BM},\mathrm{\acute{e}t}}_2(E,\mathbb Z/n(-1))
\]
is surjective. If \(k=\mathbb C\), the integral cycle class map
\(\operatorname{CH}_1(E)\longrightarrow H_2(E^{\mathrm{an}},\mathbb Z)\)
is surjective as well.
\end{corollary}

\begin{proof}
The finite-coefficient surjectivity over \(k\) in
Proposition~\ref{prop:finite-coefficients} is also the hypothesis of Tian's
special-fiber theorem \cite[Theorem~1.3, preprint version]{TianLaurent}. This gives the asserted
surjection to \'etale Borel--Moore homology. For the structure map
\(a:E\to\operatorname{Spec} k\), the target is
\(H^{-2}(E_{\mathrm{\acute{e}t}},Ra^!(\mathbb Z/n(-1)))\).
For degenerations over an algebraic complex curve, Tian also obtained
the corresponding conditional integral statement in the same work.
For a model over the formal power series
ring we pass from the finite coefficients above to integer coefficients
as follows.

Suppose \(k=\mathbb C\). Finite-coefficient comparison identifies this
Borel--Moore cycle map with the topological one. Indeed, after embedding
\(E\) in \(\mathbb P^N\), comparison for cohomology with supports and
duality in the smooth ambient space identify the targets and the
fundamental classes of curves. Since \(E\) is proper, its topological
Borel--Moore homology is ordinary homology.
The universal coefficient injection
\[
 H_2(E^{\mathrm{an}},\mathbb Z)/n
       \ \lhook\joinrel\longrightarrow\ H_2(E^{\mathrm{an}},\mathbb Z/n)
\]
carries the reduction of each integral curve class to its class modulo
\(n\). Thus for every integral class \(\alpha\) and every \(n>0\), a
one-cycle on \(E\) represents \(\alpha\) modulo \(nH_2(E^{\mathrm{an}},\mathbb Z)\).
The cokernel of the integral cycle map is finitely generated since
\(E^{\mathrm{an}}\) has finite CW type. Its quotient modulo \(n\)
vanishes for every \(n>0\), so the cokernel is zero.
\end{proof}

\section{Rationally connected fibrations}\label{sec:fibrations}

For the groups $D_2(W)$ and $Z_2(W)$ introduced in the introduction,
the rational Hodge conjecture for one-cycles gives
\begin{equation}\label{eq:defect-torsion}
 Z_2(W)=D_2(W)_{\mathrm{tors}}.
\end{equation}
Indeed, hard Lefschetz and the Lefschetz $(1,1)$ theorem imply that
the algebraic curve classes span the rational Hodge classes. Thus a
class is integral Hodge precisely when some positive multiple is
algebraic: after a rational equality, a further multiple kills any
remaining integral torsion discrepancy. Equivalently, the integral
Hodge subgroup is the saturation of $H_{2,\mathrm{alg}}(W,\mathbb Z)$.
This also proves \eqref{eq:defect-torsion} for torsion classes.

\begin{proof}[Proof of Theorem~\ref{thm:general-fibration}]
Use integral Borel--Moore homology and let
$\operatorname{KH}_a(W,\mathbb Z)$ denote the Kato homology associated
with the bottom row of its niveau spectral sequence. For smooth
varieties there are natural identifications in degrees zero and one
with Borel--Moore homology and a natural exact sequence
\[
 \operatorname{CH}_1(W)\longrightarrow H_2^{\mathrm{BM}}(W,\mathbb Z)
 \longrightarrow\operatorname{KH}_2(W,\mathbb Z)\longrightarrow0;
\]
see \cite[\S\S1--3, preprint version]{TianLaurent}. Passing to cycles modulo algebraic
equivalence, as in the integral formulation there, does not change the
image of the cycle class map.

For every positive-dimensional smooth projective rationally connected
$W$, simple connectedness and Theorem~\ref{thm:main} therefore give
$\operatorname{KH}_1(W,\mathbb Z)=
\operatorname{KH}_2(W,\mathbb Z)=0$ and
$\operatorname{KH}_0(W,\mathbb Z)=\mathbb Z$. The same statements
are immediate for a point. Thus Tian's property
$\mathrm{RC}(n,2)$ holds for every $n$.

We spell out the dimension induction needed to apply
\cite[Theorem~6.1, preprint version]{TianLaurent}.
Its implications are
\[
 \begin{split}
 \mathrm R(n,2)+\mathrm F(n,2)&\Longrightarrow\mathrm R(n+1,2), \\
 \mathrm R(n,2)+\mathrm F(n,2)&\Longrightarrow\mathrm D(n+1,2), \\
 \mathrm{RC}(n,2)&\Longrightarrow\mathrm S(n,2), \\
 \mathrm D(n,2)+\mathrm S(n,2)&\Longrightarrow\mathrm F(n,2).
 \end{split}
\]
Here $\mathrm R$, $\mathrm D$, $\mathrm S$, and $\mathrm F$ are,
respectively, the resolution, degeneration, smooth fibration, and
fibration properties defined there. Each property includes the
surjectivity assertion in degree three required by the induction.
The properties $\mathrm R(1,2)$ and $\mathrm F(1,2)$ provide the
initial cases. A klt curve is smooth, so its resolution is an
isomorphism. A rationally connected fibration with total dimension at
most one is either an isomorphism of smooth curves or the projection
of $\mathbb P^1$ to a point. The identity case gives all required
comparisons, and the projection case uses the vanishing of positive
Kato homology of $\mathbb P^1$. Zero-dimensional cases are immediate.
If $\mathrm R(n,2)$ and
$\mathrm F(n,2)$ hold, the first two implications give
$\mathrm R(n+1,2)$ and $\mathrm D(n+1,2)$; the third gives
$\mathrm S(n+1,2)$, and the fourth gives $\mathrm F(n+1,2)$.
Thus $\mathrm F(n,2)$ holds for all $n$.

Apply $\mathrm F(\dim V,2)$ to $p$. It gives the isomorphism
\[
 p_*:\operatorname{KH}_2(V,\mathbb Z)
        \xrightarrow{\ \sim\ }\operatorname{KH}_2(B,\mathbb Z).
\]
Both varieties are proper, so their Borel--Moore homology is ordinary
homology. The displayed cycle exact sequence identifies this map with
$D_2(V)\to D_2(B)$. Taking torsion subgroups and using
\eqref{eq:defect-torsion} proves the second assertion.
\end{proof}

\begin{proof}[Proof of Corollary~\ref{cor:mrc-small}]
Choose a smooth projective model $B$ of the maximal rationally
connected quotient and resolve the rational quotient map. This gives
a projective birational morphism $\mu:\widetilde V\to V$ and a
projective surjective morphism $\widetilde V\to B$ with rationally
connected geometric generic fiber; see \cite[Chapter~IV, \S5]{KollarBook}.
Theorem~\ref{thm:general-fibration} gives
$Z_2(\widetilde V)\simeq Z_2(B)$. The latter group vanishes: in
dimension two this is the integral Lefschetz $(1,1)$ theorem, and in
dimensions zero and one it is immediate.

For completeness, the required descent to $V$ is integral. If
$d=\dim V\geq1$ and
$\alpha\in H^{2d-2}(V^{\mathrm{an}},\mathbb Z)$ is a Hodge class,
then $\mu^*\alpha$ is an integral Hodge class on $\widetilde V$.
It is the class of a one-cycle $z$. The projection formula and the
degree-one identity give
$\operatorname{cl}(\mu_*z)=\mu_*\mu^*\alpha=\alpha$.
The zero-dimensional case has no nonzero one-cycle classes.
\end{proof}

The preceding comparison is an application of Tian's theorem. For
smooth fibrations the following direct argument also identifies the
generators of the homological kernel.

\begin{proposition}\label{prop:smooth-fibration}
Suppose that $p:V\to B$ satisfies the hypotheses of
Theorem~\ref{thm:general-fibration} and is smooth. Fix $b\in B$,
put $F=V_b$, and let $\Gamma=\pi_1(B^{\mathrm{an}},b)$. There is an
exact sequence
\begin{equation}\label{eq:fibration-homology}
 H_2(F^{\mathrm{an}},\mathbb Z)_\Gamma
 \longrightarrow H_2(V^{\mathrm{an}},\mathbb Z)
 \xrightarrow{p_*} H_2(B^{\mathrm{an}},\mathbb Z)
 \longrightarrow0.
\end{equation}
The kernel of $p_*$ is generated by the classes of rational curves in
$F$, and $p_*:\operatorname{CH}_1(V)\to\operatorname{CH}_1(B)$ is
surjective. These assertions give a direct proof of both isomorphisms
in Theorem~\ref{thm:general-fibration} in the smooth case.
\end{proposition}

\begin{proof}
Rational connectedness is invariant under smooth projective
deformation \cite[Chapter~IV, \S3]{KollarBook}, so every fiber is
rationally connected. Ehresmann's theorem makes $p^{\mathrm{an}}$ a
differentiable fiber bundle. Since $H_1(F^{\mathrm{an}},\mathbb Z)=0$,
its integral homology Serre spectral sequence gives
\eqref{eq:fibration-homology}.
Indeed, in total degree two the only nonzero terms are at $(0,2)$
and $(2,0)$. The only possible nonzero incoming differential to
$(0,2)$ is $d_3$ from $(3,0)$; it merely introduces relations in
the first arrow. The term $(2,0)$ survives unchanged.
If $F$ is positive-dimensional, Theorem~\ref{thm:main} proves the
assertion about the kernel, including its torsion. If $F$ is a point,
the first term is zero and the assertion is immediate.

The pushforward
$\operatorname{CH}_1(V)\to\operatorname{CH}_1(B)$ is surjective.
To see this, take the normalization $\widetilde C\to C$ of any
integral curve $C\subset B$. The base change
$V\times_B\widetilde C\to\widetilde C$ is a smooth projective family
with rationally connected fibers, so it has a section by
\cite[Theorem~1.1]{GHS}. The pushforward to $V$ of the section has
image $[C]$ under $p_*$. Since the kernel in homology is algebraic,
this proves the first asserted isomorphism.

Proper pushforward is a morphism of pure rational Hodge structures on
second homology, and its kernel is of type $(-1,-1)$. Consequently,
every integral lift of a Hodge class on $B$ is a Hodge class on $V$:
its components of other Hodge types map to zero and hence vanish.
Thus the first isomorphism restricts to the asserted isomorphism of
integral Hodge defects.
\end{proof}

\begin{corollary}[A section and one fiber]\label{cor:family}
Let \(p:V\to B\) be a smooth projective surjective morphism with
rationally connected fibers over a smooth connected projective complex
curve. Fix a fiber \(F=V_b\) and set \(\Gamma=\pi_1(B^{\mathrm{an}},b)\).
Any algebraic section \(s\) induces a decomposition
\[
 H_2(V^{\mathrm{an}},\mathbb Z)
  \simeq H_2(F^{\mathrm{an}},\mathbb Z)_{\Gamma}
       \oplus \mathbb Z [s(B)],
\]
where the subscript denotes coinvariants for monodromy. In particular,
the class of one section and the classes of rational curves in this
single fiber generate \(H_2(V^{\mathrm{an}},\mathbb Z)\).
\end{corollary}

\begin{proof}
An algebraic section exists by Graber, Harris and Starr
\cite[Theorem~1.1]{GHS}. The analytification of \(p\) is a locally
trivial differentiable fiber bundle. In its integral homology Serre
spectral sequence the row \(q=1\) vanishes because \(H_1(F,\mathbb Z)=0\),
and the columns \(p>2\) vanish because \(B^{\mathrm{an}}\) is a real
surface. The terms in total degree two that survive are therefore
\(E^\infty_{0,2}=H_2(F^{\mathrm{an}},\mathbb Z)_{\Gamma}\) and
\(E^\infty_{2,0}=H_2(B^{\mathrm{an}},\mathbb Z)=\mathbb Z[B]\).
The edge maps are induced by inclusion of \(F\) and projection to \(B\).
The section splits the projection. When \(F\) has positive dimension,
Theorem~\ref{thm:main} supplies the rational curves generating the
first summand. For a point this summand is zero. If \(B\) has positive
genus, every rational curve in \(V\) maps to a point of \(B\), so the
section accounts for the generator that projects to \([B]\).
\end{proof}

\begin{remark}[The role of the base]\label{rem:base}
The Hodge defect can persist when the base has dimension at least
three. For example, let $B\subset\mathbb P^4$ be a very general
smooth hypersurface of degree $125$. Koll\'ar's divisibility theorem,
as stated in \cite[Theorem~1.1]{HV}, says that every curve on $B$
has degree divisible by $5$, whereas $H_2(B^{\mathrm{an}},\mathbb Z)$
has a generator of hyperplane degree one. Thus $Z_2(B)$ has a
nonzero quotient $\mathbb Z/5$. Applying
Theorem~\ref{thm:general-fibration} to
$B\times\mathbb P^1\to B$ preserves this defect. The total space is
uniruled, and its integral Hodge conjecture for one-cycles fails.
This is a consequence of Koll\'ar's existing example, included to
specify the scope of Corollary~\ref{cor:mrc-small}.
\end{remark}

\emph{AI Declaration.}  GPT-6.2 Sol  was used in developing and
the proof  the manuscript. They take responsibility for the text and the
mathematical arguments.

\end{document}